\documentclass[11pt]{amsart}
\usepackage{amsmath,amssymb,graphicx}
\usepackage{booktabs,array,microtype,xcolor}
\usepackage[letterpaper,textwidth=5.65in,textheight=8.55in,centering]{geometry}
\definecolor{linkblue}{RGB}{26,67,94}
\usepackage[colorlinks=true,linkcolor=linkblue,citecolor=linkblue,urlcolor=linkblue]{hyperref}
\hypersetup{pdftitle={Transversality for Unicritical Correspondences: The General Theorem and Quantitative Expansion},pdfauthor={Marco Mandap},pdfsubject={General transversality at Misiurewicz parameters},pdfkeywords={unicritical correspondence, transversality, Misiurewicz, formal verification}}
\newtheorem{theorem}{Theorem}
\newtheorem{corollary}[theorem]{Corollary}
\newtheorem{lemma}[theorem]{Lemma}
\theoremstyle{remark}
\newtheorem{remark}[theorem]{Remark}
\newcommand{\C}{\mathbb C}
\newcommand{\muq}{\mu_q}
\title[Transversality for unicritical correspondences]{Transversality for Unicritical Correspondences: The General Theorem and Quantitative Expansion}
\author{Marco Mandap}
\address{Mathematics Department, College of Science, Bulacan State University, Guinhawa, City of Malolos, Bulacan 3000, Philippines}
\email{marco.mandap@bulsu.edu.ph}
\date{Revised January 1, 2027}
\begin{document}
\begin{abstract}
We establish transversality at every Misiurewicz parameter of the unicritical correspondence \((w-c)^q=z^p\), for integers \(p>q\ge1\). The reduced exponent and a norm obstruction reduce a hypothetical tangency to an antipodal closing relation in the quadratic family. For quadratic denominators \(q\ge12\), including the family left open by Morales and Siqueira, a two-successor trapping annulus excludes small moduli along the critical-value orbit and yields uniform expansion. The complementary cases follow from reduction in characteristic two and a finite-ring Frobenius argument. A Lean~4 development, freshly replayed, checks the qualitative theorem in its local itinerary-germ formulation. We further construct a parameter-dependent trapping annulus for sufficiently large denominators at fixed rational exponent, and derive an explicit lower bound for the normalized closing derivative and bounds on the local similarity factor. These quantitative extensions are proved in the manuscript, separately from the formal verification.
\end{abstract}
\maketitle

\section{Introduction}\label{sec:intro}

The similarity between the Mandelbrot set and Julia sets near strictly preperiodic parameters, established by Tan Lei \cite{Tan} in the quadratic polynomial family, motivates the corresponding problem for multivalued dynamics. In the unicritical family
\[
 \mathbf f_c(z)=\{w\in\C:(w-c)^q=z^p\},\qquad p>q\ge1,
\]
the filled Julia set $K_c$ consists of points with at least one bounded forward orbit, and the Multibrot set is $M_{p,q}=\{c:0\in K_c\}$. A Misiurewicz parameter has a unique bounded, strictly preperiodic critical orbit. Siqueira's subhyperbolicity theorem \cite{SiqueiraSub} gives repulsion of its eventual cycle; his similarity theorem \cite[Theorem B]{SiqueiraSimilarity} gives the local comparison of $M_{p,q}$ and $K_a$ provided that a certain closing function has nonzero derivative. It is this last condition, rather than expansion in an orbifold metric alone, that is at issue here.

The distinction between parameter and dynamical planes goes back to the classical developments of Julia and Fatou, the quadratic parameter studies of Mandelbrot, and the systematic theory of Douady and Hubbard \cite{Julia,FatouI,Mandelbrot,DH}. For correspondences, Siqueira and Smania's holomorphic-motion framework \cite{SS} and Siqueira's work on hyperbolic dynamics and dimension \cite{SiqueiraHyper,SiqueiraDim} provide the antecedents of the Misiurewicz theory. The multiplicity of forward images is essential: the reduced rational number $p/q$ specifies the modulus of a branch, but not the number of branches. In particular, $(2,1)$ and $(4,2)$ have the same ratio but different dynamics.

\subsection*{Prior results and the remaining obstruction}
Siqueira \cite[Section 1.5 and Theorem 3.1]{SiqueiraSimilarity} formulated the conjecture for $p>q>1$ and settled $(4,2)$. Version~1 of the present arXiv paper, submitted on 9 December 2026 \cite{M}, states the coprime theorem; its Section 6 also identifies the remaining obstruction to the valuation argument as the reduced quadratic exponent with antipodal incoming points. The argument below makes that arithmetic obstruction explicit and extends the scope of the original paper. On 12 December 2026, Morales and Siqueira \cite[Theorem C]{MS} established a broader theory of existence and arithmetic of Misiurewicz parameters and proved transversality except for the exponent family
\[
 p=2q,\qquad q=2^e h,\qquad e\ge2,\quad h>1\text{ odd}.
\]
Their first exceptional pair is $(24,12)$. The arguments below do not seek to reassign the results proved in \cite{MS}, or to establish priority by inference from submission dates.

On 17 December 2026, Smania \cite{Smania2026} established positive transversality for periodic critical points of the real family $x\mapsto |x|^\alpha+c$, $\alpha>1$, using bounds on sums of inverse derivatives. This is related to the normalization in Section~\ref{sec:quantitative}, but concerns a real, periodic-critical setting, rather than complex correspondences at strictly preperiodic parameters. The present argument obtains nonvanishing of a complex closing derivative from the uniqueness of bounded continuation and a Euclidean expansion estimate, not from positivity on the real line.

The contribution of the present manuscript is to overcome the remaining obstruction using the uniqueness of bounded continuation. For $p=2q$ and $q\ge12$, an annulus in the dynamical plane admits two bounded continuations through every point. Entry into this annulus contradicts uniqueness of the critical orbit, and an escape estimate precludes jumping across it. The resulting Euclidean expansion rules out cancellation in the derivative recurrence. For completeness, we give independent arithmetic proofs of the other cases, using finite-module integrality, a norm estimate and reduction modulo two in the actual itinerary ring.

\subsection*{Organization and formal scope}
Section~\ref{sec:statement} states the theorem and identifies the local closing function with the one in Siqueira's conjecture. Sections~\ref{sec:arithmetic}, \ref{sec:fixed} and \ref{sec:small} give the qualitative proof corresponding to the archived Lean development. Sections~\ref{sec:annulus} and \ref{sec:quantitative} strengthen the radial and derivative estimates. Section~\ref{sec:consequence} gives the local-similarity consequence using Siqueira's theorem. Section~\ref{sec:formal} records exactly what is and is not formally checked. This revision extends the original coprime-exponent paper \cite{M} and includes quantitative improvements. It replaces the earlier scope with an all-exponent statement; the original valuation argument is discussed in Remark~\ref{rem:valuation}.

\section{The general transversality theorem}\label{sec:statement}

Fix integers $p>q\ge1$. A parameter $a\in\C$ is \emph{Misiurewicz} if the critical point $0$ has exactly one bounded forward orbit and that orbit is strictly preperiodic, as in \cite[Definition 1.2]{SiqueiraSimilarity}. Since the first step is uniquely $0\mapsto a$, the bounded orbit of the critical value is also unique. Write
\[
 0\longmapsto z_0=a\longmapsto z_1\longmapsto\cdots,\qquad
 z_{\ell+j+n}=z_{\ell+j}\quad(j\ge0),
\]
where $\ell$ is the minimal preperiod measured from $a$ and $n\ge1$ is the exact period.
No $z_j$ is zero: otherwise the orbit of $0$ would repeat a return to $0$, and uniqueness would make the critical orbit periodic. Nor is $a$ on the periodic cycle, since the only preimage of $a$ is $0$. Thus $\ell\ge1$.

At each pair $(z_j,z_{j+1})$, the equation
$(w-c)^q=z^p$ has nonzero partial derivative $q(z_{j+1}-a)^{q-1}$ with respect to $w$ (including $q=1$). The holomorphic implicit function theorem gives a unique local branch $w=f_{j,c}(z)$ through this pair. Starting at $F_0(c)=c$, define recursively
\[
 F_{j+1}(c)=f_{j,c}(F_j(c)),\qquad F_j(a)=z_j.
\]
Each finite composition defines a germ near $a$; we make no assertion of a common domain for all $j$. Put
\[
 W(c)=F_{\ell+n}(c)-F_\ell(c).
\]
Writing $g_c$ for the preperiodic branch composition and $h_c$ for the selected return map, we have $W=h_c\circ g_c(c)-g_c(c)$, precisely the closing function of \cite[Definition 3.1]{SiqueiraSimilarity}.

\begin{theorem}[All exponents]\label{cor:all}
For every pair of integers $p>q\ge1$ and every Misiurewicz parameter $a$ of the unicritical correspondence $(w-c)^q=z^p$, the closing function satisfies
\[
 W'(a)\ne0.
\]
In particular, the conjecture of \cite{SiqueiraSimilarity} holds in its full range $p>q>1$.
\end{theorem}

\begin{proof}[Proof by cases]
Theorem~\ref{thm:nonquadratic} reduces a hypothetical tangency to $p=2q$ with antipodal incoming points. Theorem~\ref{thm:fixed} treats every quadratic denominator $q\ge12$; Theorem~\ref{thm:small} treats the positive denominators below $12$, each of which is a power of two or divides twice an odd integer. These cases exhaust the domain.
\end{proof}

\begin{corollary}[Local similarity]\label{cor:similarity}
At every Misiurewicz parameter in the range of Siqueira's similarity theorem, $M_{p,q}$ and $K_a$ have asymptotically similar local models about $a$, with the scaling factor of the eventual repelling cycle.
\end{corollary}
\begin{proof}
Apply Theorem~\ref{cor:all} to discharge the transversality hypothesis of \cite[Theorem B]{SiqueiraSimilarity}.
\end{proof}

The uniqueness hypothesis cannot be discarded in the geometric proof. A polynomial collision can specify an eventually periodic itinerary even when other bounded continuations exist. The theorem therefore makes no claim about all roots of arbitrary signed itinerary polynomials, or about the full monodromy of the correspondence.

\section{Orbit integrality and the nonquadratic exponent}\label{sec:arithmetic}

The first step gives an algebraic substitute for the valuation argument in \cite[Section~4]{MS}. The orbit need only be eventually periodic here.

\begin{lemma}\label{lem:integral}
If \(z_0=a,z_1,\ldots\) is an eventually periodic critical-value orbit for \(\mathbf f_a\), every \(z_j\) is an algebraic integer.
\end{lemma}
\begin{proof}
List the finitely many distinct orbit values as \(x_1,\ldots,x_N\). For each \(i\), choose a successor \(x_{\tau(i)}\) from an occurrence of \(x_i\) in the orbit. Then \(x_i^p=(x_{\tau(i)}-a)^q\), and \(a\) is among the \(x_i\). Let \(M\subset\C\) be the \(\mathbb Z\)-span of the monomials \(x_1^{e_1}\cdots x_N^{e_N}\) with each \(e_i<p\). Every orbit monomial belongs to \(M\), by induction on total degree: if some \(e_i\ge p\), substitute \((x_{\tau(i)}-a)^q\) for a factor \(x_i^p\) and expand; the new monomials have strictly smaller total degree since \(q<p\). Thus \(1\in M\), \(M\) is finitely generated, and multiplication by each \(x_i\) preserves \(M\). By the determinant trick, each \(x_i\) satisfies a monic integer polynomial: a matrix over \(\mathbb Z\) representing multiplication on a finite generating list gives a monic polynomial annihilating \(M\), hence annihilating \(1\). This proves the claim.
\end{proof}

\begin{lemma}\label{lem:norm}
Let \(\theta\ne1\) be a root of unity and \(r\ge2\) an integer. If \((1-\theta)/r\) is an algebraic integer, then \(r=2\) and \(\theta=-1\).
\end{lemma}
\begin{proof}
All complex conjugates of \((1-\theta)/r\) have modulus at most \(2/r\). Their product in absolute value is the absolute value of a nonzero integer norm. Hence \(r=2\), and all conjugates have modulus one. In particular \(|1-\theta|=2\), which on the unit circle forces \(\theta=-1\).
\end{proof}

\begin{theorem}\label{thm:nonquadratic}
If the closing derivative vanishes at a Misiurewicz parameter of \(\mathbf f_a\), then \(p=2q\) and \(z_{\ell+n-1}=-z_{\ell-1}\). In particular transversality holds for \(p\ne2q\).
\end{theorem}
\begin{proof}
For general \(p/q\), let \(F_j\) be the local critical itinerary germs obtained by following the chosen branches from \(F_0(c)=c\), with \(F_j(a)=z_j\), and write \(D_j=F'_j(a)\). The critical-value orbit cannot revisit \(0\): a return would give a bounded periodic critical orbit by repeating the prefix, contradicting uniqueness and strict preperiodicity. Nor can \(z_0=a\) be on the cycle, since the only preimage of \(a\) is \(0\); hence \(\ell\ge1\). If \(u_j=(z_{j+1}-a)/z_j\), then \(u_j^q=z_j^{p-q}\). Lemma~\ref{lem:integral} and integrality under taking roots of monic polynomials show that each \(u_j\) is integral. Differentiating the branch equation gives
\[
 D_0=1,\qquad D_{j+1}=1+\frac rs u_jD_j,\qquad p/q=r/s,\quad (r,s)=1.
\]
For clarity, in this differentiation the common nonzero image displacement is \(z_{j+1}-a\); multiplying the differentiated equation by it and using the orbit relation gives the displayed recursion.

Write \(\mathcal O\) for the ring of algebraic integers and put \(\Delta_j=s^jD_j\). The recursion gives \(\Delta_{j+1}=s^{j+1}+r u_j\Delta_j\), so \(\Delta_j\) is integral and \(\Delta_j\equiv s^j\pmod{r\mathcal O}\). Let \(i=\ell-1\) and \(m=\ell+n-1\). Then \(z_{m+1}=z_{i+1}\), and \(\theta=z_m/z_i\) is a \(p\)-th root of unity distinct from one. Indeed, the incoming images coincide. Each point on the unique bounded orbit has at most one bounded continuation, since a second one could be appended to the critical prefix. If \(z_m=z_i\), their bounded tails would therefore agree and the period \(n\) would already start at \(i\), contrary to minimality of \(\ell\). If \(W'(a)=0\), then \(D_{m+1}=D_{i+1}\). Cancelling the common nonzero image displacement in the recursion yields \(D_m=\theta D_i\). Thus \(s^m(1-\theta)\in r\mathcal O\). B\'ezout removes the factor \(s^m\), so Lemma~\ref{lem:norm} gives \(r=2\) and \(\theta=-1\). Since \(r>s\ge1\), this means \(p=2q\), as claimed.
\end{proof}
\begin{remark}[Relation to the valuation proof]\label{rem:valuation}
The factorization underlying the December 9 argument is visible directly in the preceding proof. With $i=\ell-1$, $m=\ell+n-1$, $\theta=z_m/z_i$ and spatial derivative $d_i=(p/q)u_i$, one has
\[
 W'(a)=\frac{d_i}{\theta}(D_m-\theta D_i).
\]
At a prime dividing the reduced numerator $r$, the earlier valuation argument gives the exact identity $v(W'(a))=v(d_i)+v(\theta-1)$ whenever $v(\theta-1)<v(r)$ \cite[Section 6]{M}. The norm argument above instead proves qualitative nonvanishing away from the same antipodal obstruction, without choosing a prime. It does not itself furnish the earlier exact local valuation.
\end{remark}

\section{The fixed annulus and the wild quadratic case}\label{sec:fixed}

\begin{theorem}[Fixed-radius expansion]\label{thm:fixed}
Suppose $p=2q$, $q\ge12$ and $a$ is Misiurewicz. Every point $z_j$ of the critical-value orbit satisfies $|z_j|>17/10$, and $W'(a)\ne0$.
\end{theorem}

For the quadratic exponent the selected branches have polynomial form. Write $\sigma_j^q=1$ and
\[
 z_{j+1}=a+\sigma_jz_j^2,\qquad
 F_{j+1}(c)=c+\sigma_jF_j(c)^2.
\]
This section provides the fixed-annulus proof corresponding to the archived Lean development.

Put \(s=5/8\), \(R=17/10\), and \(A=|a|\). The images of \(z\ne0\) are the vertices of a regular \(q\)-gon centered at \(a\), with radius \(x=|z|^2\). After rotation about the origin, their moduli have the form
\[
 G(t)=|A-x e^{it}|,\qquad
 G(t)^2=(A-x)^2+2Ax(1-\cos t),
\]
at angles \(t\) in a translate of the grid with spacing \(\delta=2\pi/q\). Two consecutive grid angles straddle any given direction; each is within \(\delta\) of that direction. Their positions are distinct modulo \(2\pi\) because \(q\ge12\).

\begin{lemma}\label{lem:parameter}
At a Misiurewicz parameter with \(q\ge12\), one has \(2\cos(2\pi/q)<A\le2\).
\end{lemma}
\begin{proof}
If \(A>2\) and \(r_j=|z_j|\), then \(r_{j+1}\ge r_j^2-A\). Starting at \(r_0=A\), the radii increase by at least \(A(A-2)>0\), since \(r^2-r-A\) is increasing for \(r\ge A\). This contradicts boundedness. The case \(a=0\) is not strictly preperiodic.

Suppose \(0<A\le2\cos\delta\). The two nearest grid vertices bracketing the direction toward the origin have squared moduli at most
\((A-x)^2+2Ax(1-\cos\delta)\). For \(0\le x\le A^2\), this convex quadratic in \(x\) is at most \(A^2\): its value at \(0\) is \(A^2\), and its value at \(A^2\) is \(A^2[1+A(A-2\cos\delta)]\). The closed disk of radius \(A\) therefore offers a continuation from every point, including \(0\), and two distinct first choices from \(a\). Continuing in the disk gives two bounded critical orbits, a contradiction.
\end{proof}

\begin{lemma}\label{lem:annulus}
If \(q\ge12\), \(R\le A\le2\), and \(s\le|z|\le R\), then \(z\) has two distinct images with moduli in \([s,R)\).
\end{lemma}
\begin{proof}
First, there are always two vertices of modulus less than \(R\). For the two grid angles bracketing zero we have \(|t|\le\delta\le\pi/6\). Since \(2(1-\cos t)\le2-\sqrt3<27/100\), their squared moduli are bounded by
\[
 B(A,x)=(A-x)^2+\frac{27}{100}Ax.
\]
The maximum of \(B\) on \([R,2]\times[s^2,R^2]\) is at one of the four corners, by convexity separately in each variable. The corner values, listed by rows \(A=R,2\) and columns \(x=s^2,R^2\), are
\[
 \begin{pmatrix}
  1.893759765625 & 2.74261\\
  2.801025390625 & 2.3527
 \end{pmatrix}.
\]
All are exact terminating decimals and below \(R^2=2.89\).

If no vertex has modulus below \(s\), the two vertices just found suffice. Otherwise, start at a vertex of modulus below \(s\). There is a vertex of modulus above \(R\): take one with angular distance at most \(\delta\) from \(\pi\), so \(\cos t\le0\) and \(G(t)^2\ge A^2+x^2>R^2\). Follow the two internally vertex-disjoint polygon paths from the low vertex to that high vertex. On either path, consecutive moduli differ by at most \(A\delta\). Indeed, \(G(t)=|A e^{-it}-x|\), and the reverse triangle inequality and \(|e^{iu}-e^{iv}|\le|u-v|\) give the bound. Moreover \(A\delta\le\pi/3<21/20\) and \(s+21/20<R\). The first vertex of modulus at least \(s\) on each path is therefore strictly below \(R\); neither is the high endpoint. The two vertices are distinct and belong to the annulus.
\end{proof}

\subsection*{Exclusion by uniqueness}

\begin{proof}[Proof of Theorem~\ref{thm:fixed}]
By Lemma~\ref{lem:parameter}, \(\sqrt3\le2\cos\delta<A\le2\), so \(z_0=a\) starts outside \(R\). If the bounded critical orbit entered the annulus, Lemma~\ref{lem:annulus} would give two distinct next images, each admitting a bounded continuation in the annulus by successive choices. Appending these continuations to the common prefix would contradict uniqueness. Nor can an orbit point jump from outside \(R\) to inside \(s\) in one step, since
\[
 |a+\sigma z^2|\ge |z|^2-A>R^2-2=0.89>s
 \qquad (|z|>R,\ \sigma\in\muq).
\]
Induction proves \(|z_j|>R\) for every \(j\).

Let \(v_j=F_j'(a)\) and \(d_j=2\sigma_j z_j\). Then \(v_0=1\) and
\(v_{j+1}=1+d_jv_j\), with \(|d_j|>2R=17/5\). The coefficients \(d_j\) are periodic on the tail: the orbit there is periodic, and its nonzero points and next images uniquely determine their labels. Suppose \(W'(a)=0\). Then \(v_{\ell+n}=v_\ell\), so the recurrence forces the velocity tail to repeat with period \(n\). Let \(M=\sup_j |v_j|<\infty\). The recurrence gives
\[
 \frac{17}{5}|v_j|\le |v_{j+1}-1|\le M+1.
\]
Taking the supremum yields \(M\le5/12\), contrary to \(v_0=1\). Thus \(W'(a)\ne0\).
\end{proof}

\section{Small quadratic denominators}\label{sec:small}

We prove the complementary quadratic cases by working in a finite quotient, without Hensel lifting. The argument below applies either when \(q\) is a power of two or when \(q\mid 2h\) for some odd \(h\). Every positive \(q<12\) falls into one of these two classes.

\begin{theorem}\label{thm:small}
For \(p=2q\), if \(q\) is a power of two or divides twice an odd integer, the closing derivative is nonzero at every Misiurewicz parameter.
\end{theorem}

\begin{proof}
Fix a Misiurewicz orbit and use the polynomials
\(F_{j+1}(c)=c+\sigma_j F_j(c)^2\), with \(F_0(c)=c\) and
\(\sigma_j^q=1\). Put \(D_j=F_j'(a)\). Then \(D_0=1\) and
\[
 D_{j+1}=1+2\sigma_j z_jD_j .
\]
Write \(i=\ell-1\) and \(m=\ell+n-1\). By Theorem~\ref{thm:nonquadratic}, if the closing derivative vanishes then
\[
 z_m=-z_i,\qquad D_m=-D_i .
\]
The second equality follows from cancelling the common incoming image displacement in the derivative recurrence, as in Theorem~\ref{thm:nonquadratic}.

First let \(i=0\). The incoming branch then satisfies \(\sigma_{m-1}z_{m-1}^2=-2a\), while the derivative recurrence gives
\[
 1+\sigma_{m-1}z_{m-1}D_{m-1}=0.
\]
Reduce in a residue field above \(2\) of a number field containing \(a\), the orbit, and the labels. These quantities and the \(D_j\) are integral, by Lemma~\ref{lem:integral} and the recurrences. The first equality gives \(\overline{z_{m-1}}=0\), because the image of a root of unity is a unit. The second equality then reads \(1=0\). Thus it suffices to handle \(i>0\).

Set
\[
 \alpha=\sigma_{m-1},\quad \beta=\sigma_{i-1},\qquad
 x=z_{m-1},\quad y=z_{i-1}.
\]
The two closing identities and the derivative recurrence give
\begin{align}
 \alpha x^2+\beta y^2&=-2a,\quad
 \beta y^2-\alpha x^2=2z_i,\label{eq:small-seam}\\
 1+\alpha xD_{m-1}+\beta yD_{i-1}&=0.\label{eq:small-derivative}
\end{align}
If \(q\) is a power of two, all labels reduce to \(1\) in a residue field above \(2\). All the \(D_j\) also reduce to \(1\) by their recurrence. The first equation of \eqref{eq:small-seam} gives \(\bar x^2+\bar y^2=0\), hence \(\bar x=\bar y\) in the field. Equation~\eqref{eq:small-derivative} again gives \(1=0\).

It remains to take \(q\mid 2h\) with \(h\) odd. Let \(K\) be a number field containing \(a\), the orbit, and the labels, and let \(R\subset K\) be the \(\mathbb Z\)-algebra generated by \(a\) and all \(2h\)-th roots of unity in \(K\). In particular \(z_j,D_j\in R\). The generators are a finite set of integral elements, so \(R\) is a finite \(\mathbb Z\)-module. Its quotient \(S=R/2R\) is finite and nonzero: otherwise \(1/2\) would belong to \(R\), even though \(R\) consists of algebraic integers. Bars will now denote reduction into \(S\), which need not a priori be a field or reduced. In \(S\) we have \(\bar D_j=1\) for all \(j\), and
\begin{equation}\label{eq:squares-small}
 \bar\alpha \bar x^2+\bar\beta\bar y^2=0,\qquad
 1+\bar\alpha\bar x+\bar\beta\bar y=0.
\end{equation}

We first show that either \(\bar\alpha=\bar\beta\) or \(\bar\alpha+\bar\beta\) is a unit in \(S\). If \(\alpha^2=\beta^2\), then \(\alpha=\pm\beta\) in \(K\), proving the first alternative. Otherwise \(u=(\alpha/\beta)^2\ne1\) has \(u^h=1\), so \(1+u+\cdots+u^{h-1}=0\) already in \(R\). If a maximal ideal of \(S\) contained \(\bar\alpha+\bar\beta\), the two labels would coincide in its residue field and \(u\) would map to \(1\), making this sum equal to \(h=1\). This is impossible, so the sum of the labels is a unit. In the equal-label alternative, the first equation in \eqref{eq:squares-small} gives \(\bar\alpha(\bar x+\bar y)^2=0\); the second gives \(\bar\alpha(\bar x+\bar y)=-1\). Squaring the latter and using the former contradicts \(1\ne0\).

In the unit alternative we show that squaring on \(S\) is injective by proving it surjective. Every generator other than \(\bar a\) is a square: if \(\sigma^{2h}=1\), then \(\sigma^h=\pm1\), so
\[
 \sigma=\pm\bigl(\sigma^{(h+1)/2}\bigr)^2,\qquad
 \bar\sigma=\bigl(\overline{\sigma^{(h+1)/2}}\bigr)^2.
\]
The image of the squaring map is a subring of \(S\). The orbit recurrence shows that each \(\bar z_j\) is \(\bar a\) plus a square, including \(j=0\). Hence the second equation in \eqref{eq:squares-small} says \((\bar\alpha+\bar\beta)\bar a\) is a square. The unit \(\bar\alpha+\bar\beta\) is itself a square, and the inverse of a square unit is a square. Therefore \(\bar a\) too is a square. Since all generators of \(S\) are squares, the squaring map is surjective and, by finiteness, injective.

Write \(\alpha=\epsilon_\alpha A_1^2\), \(\beta=\epsilon_\beta B_1^2\) with
\(\epsilon_\alpha,\epsilon_\beta\in\{1,-1\}\), and put \(X=A_1x\) and \(Y=B_1y\). The first seam identity gives \(\bar X^2=\bar Y^2\); by injectivity of squaring, \(X-Y\in2R\). Also \(X+Y\in2R\), so \(X^2-Y^2\in4R\). If the signs are opposite, the first identity of \eqref{eq:small-seam} now yields \(a\in2R\). The orbit recurrence would give \(\bar z_j=0\) for all \(j\), contradicting the second equation of \eqref{eq:squares-small}. If the signs agree, the second seam identity gives \(z_i\in2R\). In particular \(z_i/2\) is an algebraic integer.

For any complex embedding of \(K\), the conjugate orbit still takes finitely many values. Let \(M\) be the largest modulus of these orbit points. The image of a point of modulus \(M\) has distance \(M^2\) from the conjugate parameter, which is itself an orbit point. Consequently \(M^2\le2M\), and every conjugate of \(z_i/2\) has modulus at most one. This is a nonzero algebraic integer, so the absolute value of its norm is a positive integer. Every conjugate must therefore have modulus one, and \(|z_i|=2\). The next point gives \(4=|z_{i+1}-a|\le2+|a|\), so \(|a|=2\). The only point at distance \(4\) from \(a\) in the closed disk of radius \(2\) is \(-a\). Starting from \(z_0=a\), this forces \(z_j=-a\) for every \(j\ge1\), contrary to \(z_m=-z_i\) with \(m>i>0\). This completes the proof.
\end{proof}

\section{A parameter-dependent annulus for arbitrary rational exponent}
\label{sec:annulus}

The fixed annulus suffices for the general theorem. We now strengthen it by allowing the radius to depend on the exponent, the number of branches and the parameter itself. The construction uses only the geometry of the image polygon and uniqueness of the bounded critical orbit.

\begin{theorem}[Quantitative trapping and expansion]\label{thm:general-annulus}
Let $r=p/q>1$, $\delta=2\pi/q$, $t=\cos\delta>0$, and put
\[
 R=(2t)^{1/(r-1)},\qquad T=2^{1/(r-1)},\qquad
 L=T/R,\qquad b=2t/3^r .
\]
Assume
\begin{equation}\label{eq:five-conditions}
\begin{gathered}
 L+1<4t^2,\qquad L^2+b^2-2Lbt<1,\\
 L\delta<2/3,\qquad 2t-L>1/3,\qquad rt>1.
\end{gathered}
\end{equation}
Suppose $a\ne0$ has exactly one bounded forward critical orbit. Write $A=|a|$. Then $R<A\le T$. There exists a largest root $\rho_a\in(R,A)$ of
\begin{equation}\label{eq:parameter-radius}
 A^2+\rho^{2r}-2At\rho^r-\rho^2=0 .
\end{equation}
Every point $z_j$ of the critical-value orbit satisfies
\[
 R<\rho_a<|z_j|\le T .
\]
If $d_j$ is the spatial derivative of the selected branch at $z_j$, then
\[
 |d_j|>D_a:=r\rho_a^{r-1}>D:=2rt>2 .
\]
For every fixed $r>1$, the conditions \eqref{eq:five-conditions} hold for all sufficiently large $q$ with $p/q=r$.
\end{theorem}

\begin{proof}
For any $z\ne0$, the $q$ images of $z$ are the vertices of a regular polygon centered at $a$ with radius $x=|z|^r$. Up to a common rotation, their moduli have the form
\[
 G(\phi)=|A-xe^{i\phi}|=|Ae^{-i\phi}-x|
\]
on a translate of the angular grid of spacing $\delta$. In particular, two distinct grid vertices bracket the direction towards the origin, each at angular distance at most $\delta$. We may use these two vertices also when one lies exactly on the direction, by taking one of its neighbors. The hypotheses imply $t>1/\sqrt2$ and $\delta<\pi/2$, so the grid has sufficiently many distinct vertices.

\emph{The parameter and escape bounds.}
If $A>T$, the reverse triangle inequality gives
$|z_{j+1}|\ge |z_j|^r-A$. Starting from $|z_0|=A$, the radial increment is bounded below by $A^r-2A>0$, since $x^r-x-A$ is increasing for $x\ge A$. This contradicts boundedness. Thus $A\le T$. More generally, an orbit point of modulus $x>T$ escapes under the same inequality: for $x\ge x_0>T$, $x^r-x-A\ge x_0^r-x_0-A>0$. Hence every point of a bounded orbit has modulus at most $T$.

If $0<A\le R$, every nonzero point in the disk of radius $A$ has two images with squared moduli at most
\[
 A^2+x^2-2Atx\le A^2,
 \qquad 0<x=|z|^r\le A^r\le 2At .
\]
The image of zero is $a$. In particular there are two distinct choices from $a$, both with a bounded continuation in that disk. This contradicts uniqueness. Hence $A>R$.

\emph{The improved outer radius.}
Write
$E_A(s)=A^2+s^{2r}-2At s^r-s^2$.
Using $R^{r-1}=2t$ and $1<A/R\le L$, we have
\[
 \frac{E_A(R)}{R^2}
 = (A/R-1)(A/R+1-4t^2)<0,
 \qquad E_A(A)=A^{r+1}(A^{r-1}-2t)>0.
\]
Continuity gives a root in $(R,A)$, and the zero set in $[R,A]$ is compact with neither endpoint belonging to it. Its largest member is $\rho_a$. Neither uniqueness of the root nor differentiability of $a\mapsto\rho_a$ is needed.

\emph{Two continuations in the closed annulus.}
Set $\rho=\rho_a$ and consider the annulus $\rho/3\le |z|\le\rho$. In units of $\rho$, put $u=A/\rho\in(1,L]$, $v=x/\rho$ and
\[
 B(u,v)=u^2+v^2-2uvt.
\]
The two bracketing vertices have squared normalized radii bounded by $B(u,v)$. The lower endpoint of $v$ is $b'=\rho^{r-1}/3^r\ge b$, and $b'\le 2/3^r<2/3<t\le ut$, by $\rho<A\le T$ and the first inequality of \eqref{eq:five-conditions}. On $[b,b']$, $B(u,v)$ is nonincreasing in $v$. At $u=1$, $B(1,b)<1$ because $0<b<2t$; at $u=L$, $B(L,b)<1$ by hypothesis. Convexity in $u$ gives $B(u,b')\le B(u,b)<1$. At the upper endpoint of $v$, namely $\rho^{r-1}$, equation \eqref{eq:parameter-radius} gives $B(u,\rho^{r-1})=1$. By convexity in $v$, throughout the annulus the two bracketing moduli are at most $\rho$.

If neither bracketing vertex lies below $\rho/3$, these are the two required images. Otherwise take a vertex below $\rho/3$ and another whose angular distance from the direction opposite the origin is at most $\delta$. Since $\delta<\pi/2$, the latter has modulus strictly greater than $A>\rho$. Along each of the two internally vertex-disjoint polygon paths joining these vertices, successive moduli differ by at most $A\delta$, by the reverse triangle inequality applied to $G(\phi)=|Ae^{-i\phi}-x|$ and $|e^{is}-e^{it}|\le |s-t|$. Moreover
\[
 A\delta\le T\delta<2R/3<2\rho/3.
\]
The first vertex of modulus at least $\rho/3$ on each path is strictly below $\rho$, and cannot be the common high endpoint. The two crossing vertices are distinct. Thus every point of the closed annulus admits at least two images in it, each of which can be continued indefinitely within it.

\emph{Uniqueness forces expansion.}
Since $|z_0|=A>\rho$, entering the annulus would yield two distinct bounded continuations of the critical orbit. The orbit cannot skip it by a jump from above $\rho$ to below $\rho/3$, since for $|z|>\rho$ every image has modulus at least
\[
 |z|^r-A>\rho^r-A
 =\rho(\rho^{r-1}-A/\rho)
 \ge\rho(2t-L)>\rho/3.
\]
Induction gives $|z_j|>\rho$. At these nonzero points the selected local branch is holomorphic, with nonzero displacement from $a$. Differentiating $(w-a)^q=z^p$ with respect to $z$ gives
$d_j=r(z_{j+1}-a)/z_j$. Hence $|d_j|=r|z_j|^{r-1}>r\rho^{r-1}>2rt>2$.

Finally, as $q\to\infty$ with the ratio $r$ fixed, $t\to1$, $L\to1$ and $b\to2/3^r\in(0,1)$. The left sides of the inequalities converge to strict interior values: $2<4$, $(1-2/3^r)^2<1$, $0<2/3$, $1>1/3$, and $r>1$. Thus all the inequalities eventually hold.
\end{proof}

\begin{figure}[ht]
 \centering
 \includegraphics[width=.86\linewidth]{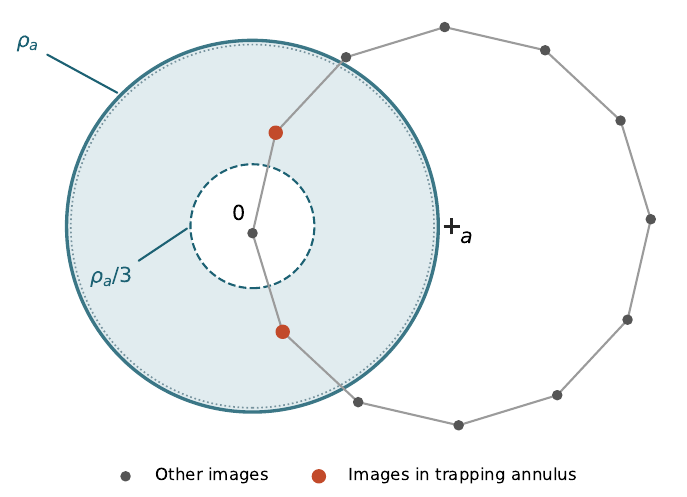}
 \caption{The two-image annulus, illustrated for $q=12$, $r=2$ and $A=1.9$. The outer solid circle is the improved radius $\rho_a$, the inner dashed circle is $\rho_a/3$, and the dotted circle is $R=2\cos(2\pi/q)$. The polygon is the image of an illustrative point with $|z|=\sqrt{A}$; it is not an assertion that this parameter is Misiurewicz.}
 \label{fig:annulus-v2}
\end{figure}

\begin{lemma}[Quadratic denominator bound]\label{lem:quadratic-v2}
For $r=2$ and $q\ge12$, all five inequalities \eqref{eq:five-conditions} hold.
\end{lemma}
\begin{proof}
Here $t\ge\sqrt3/2$, $R=2t$, $T=2$, $L=1/t$, and $b=2t/9$. Thus
\[
 L+1\le2/\sqrt3+1<3\le4t^2
\]
and
\[
 L^2+b^2-2Lbt=\frac1{t^2}+\frac{4t^2}{81}-\frac{4t}{9}
 \le\frac43+\frac4{81}-\frac{2\sqrt3}{9}<1.
\]
The last inequality is equivalent to $31<18\sqrt3$ and follows by squaring. Also
\[
 L\delta\le\frac{\pi}{3\sqrt3}<\frac23,
 \qquad 2t-L\ge\frac1{\sqrt3}>\frac13,
 \qquad 2t>1.
\]
For the angular bound one may use $\pi<22/7<2\sqrt3$.
\end{proof}

In particular the improved quadratic annulus has the explicit outer radius
\begin{equation}\label{eq:quadratic-radius}
 \rho_a=
 \left(\frac{2At+1+\sqrt{(2At+1)^2-4A^2}}2\right)^{1/2}
 >2\cos(2\pi/q).
\end{equation}
Indeed $E_A(s)$ is quadratic in $s^2$, negative at $R$ and positive at $A$, so its larger positive zero lies strictly between them. This bound responds to the parameter modulus $A$.

\section{The quantitative closing derivative}\label{sec:quantitative}

The expansion result gives a natural normalized derivative, not merely a contradiction if transversality fails. All constants below are in the Euclidean coordinate of the original correspondence.

\begin{theorem}[Normalized transversality]\label{thm:quantitative}
Assume the hypotheses of Theorem~\ref{thm:general-annulus}. Let $V_j=F_j'(a)$, $J_0=1$, and $J_j=\prod_{k=0}^{j-1}d_k$ for $j\ge1$. Define
\[
 S=\sum_{k=0}^{\infty}J_k^{-1}.
\]
Then $V_j/J_j\to S$, with the explicit tail estimate $|S-V_j/J_j|\le D_a^{-j}/(D_a-1)$, and
\begin{equation}\label{eq:velocity-margin}
 \frac{D_a-2}{D_a-1}\le|S|\le\frac{D_a}{D_a-1}.
\end{equation}
If $a$ is Misiurewicz, with preperiod $\ell$, period $n$ and cycle multiplier $\lambda=\prod_{k=\ell}^{\ell+n-1}d_k$, then
\begin{equation}\label{eq:closing-exact}
 W'(a)=(\lambda-1)J_\ell S,
 \qquad
 |W'(a)|\ge |\lambda-1|\,|J_\ell|\frac{D_a-2}{D_a-1}>0 .
\end{equation}
All these inequalities also hold with the uniform constant $D=2rt$ in place of $D_a$.
\end{theorem}

\begin{proof}
The local branches have the form $c+\psi_j(z)$ at the nonzero points under consideration: choose the local root $\psi_j$ of $z^p$ in the prescribed sheet, fixed by the image at the base parameter. The finitely many germs needed to define each $F_j$ exist even without eventual periodicity; a single neighborhood for all $j$ is not needed. Starting from $F_0(c)=c$ and differentiating gives $V_0=1$, $V_{j+1}=1+d_j V_j$. Thus division by $J_{j+1}$ and induction yield
\[
 \frac{V_j}{J_j}=\sum_{k=0}^{j}J_k^{-1}.
\]
Theorem~\ref{thm:general-annulus} implies $|J_k|>D_a^k$ for $k\ge1$. The series converges absolutely, with $|S-V_j/J_j|\le\sum_{k>j}D_a^{-k}=D_a^{-j}/(D_a-1)$, and $|S-1|\le1/(D_a-1)$. This proves \eqref{eq:velocity-margin}; it applies even if the unique bounded orbit has no periodic tail.

In the Misiurewicz case the branch derivatives are periodic for $j\ge\ell$, since each branch is determined by its nonzero input and its specified output. In particular $J_{j+n}=\lambda J_j$ for $j\ge\ell$, and $|\lambda|>D_a^n>1$. Subtracting the two finite sums gives
\[
 W'(a)= (\lambda-1)J_\ell\sum_{k=0}^{\ell}J_k^{-1}
       +\lambda J_\ell\sum_{k=\ell+1}^{\ell+n}J_k^{-1}.
\]
The infinite tail after $\ell$ is the last sum times $(1-\lambda^{-1})^{-1}$ by periodicity. This proves the exact factorization and the positive lower bound in \eqref{eq:closing-exact}.
\end{proof}

\begin{corollary}[Sharper quadratic bound]\label{cor:quadratic}
If $p=2q$ and $q\ge12$, the uniform orbit bound improves from $17/10$ to $2\cos(2\pi/q)$, and further to the parameter-dependent radius $\rho_a$ in \eqref{eq:quadratic-radius}. The normalized derivative has the lower bound in \eqref{eq:closing-exact}.
\end{corollary}
\begin{proof}
Apply Lemma~\ref{lem:quadratic-v2} and Theorems~\ref{thm:general-annulus} and \ref{thm:quantitative}, with $D_a=2\rho_a>4\cos(2\pi/q)$.
\end{proof}

For reference, Table~\ref{tab:bounds} shows uniform bounds in the quadratic case. They do not require computing the preperiodic orbit or knowing $A$; equation~\eqref{eq:quadratic-radius} further improves them when $A$ is available.

\begin{table}[ht]
\centering
\begin{tabular}{rccc}
\toprule
$q$ & uniform radius $R$ & $D$ & approx. lower bound on $|S|$\\
\midrule
12 & 1.73205 & 3.46410 & 0.59417\\
24 & 1.93185 & 3.86370 & 0.65080\\
48 & 1.98289 & 3.96578 & 0.66282\\
$\infty$ (limit) & 2 & 4 & $2/3$\\
\bottomrule
\end{tabular}
\caption{Rounded evaluations of the exact expressions $2\cos(2\pi/q)$, $4\cos(2\pi/q)$ and $(D-2)/(D-1)$, not numerical certificates.}
\label{tab:bounds}
\end{table}

\section{Consequence for local similarity}\label{sec:consequence}
Let \(a\) be a Misiurewicz parameter of \(\mathbf f_c\), and let \(\lambda_a\) be the multiplier of the selected repelling return map at its eventual cycle. As recorded in Corollary~\ref{cor:similarity}, Theorem~\ref{cor:all} discharges the hypothesis of \cite[Theorem~B]{SiqueiraSimilarity}. It follows that \(M_{p,q}\) and \(K_a\) are asymptotically self-similar about \(a\) with common scale \(\lambda_a\), and that their limit models agree up to a nonzero complex multiplication. Since \(K_a=J_a\) at such parameters by \cite{SiqueiraSub}, this gives the parameter-plane/dynamical-plane comparison described in Section~\ref{sec:intro}. It is a local statement at Misiurewicz parameters, not a global identification of \(M_{p,q}\) with a Julia set. The deduction uses Siqueira's similarity theorem; it is distinct from the transversality theorem checked by Lean.

The quantitative estimate gives more information in the geometric regime of Theorem~\ref{thm:general-annulus}. Let \(\xi(c)\) be the analytic continuation of the strictly preperiodic point \(a\) in the dynamical plane, with \(\xi(a)=a\), as in \cite[Lemma~3.2]{SiqueiraSimilarity}. Its continued itinerary has derivative sequence \(U_j\) satisfying \(U_0=\xi'(a)\), \(U_{j+1}=1+d_jU_j\). This sequence is bounded because the continued orbit is periodic after its finite prefix. Hence division by \(J_j\), followed by passage to the limit, gives
\[
 0=\xi'(a)+\sum_{k\ge1}J_k^{-1},
 \qquad 1-\xi'(a)=S.
\]
Write \(g_c\) for the preperiodic composition and \(P(c)=g_c(\xi(c))\) for the continued cycle point. Then \(F_\ell(c)=g_c(c)\), \(g_a'(a)=J_\ell\), and
\[
 F_\ell'(a)-P'(a)=J_\ell(1-\xi'(a))=J_\ell S.
\]
In the notation of \cite[Theorem~5.2 and (5.10)]{SiqueiraSimilarity}, the multiplier comparing the parameter limit model to the dynamical limit model is \(\mu_a=g_a'(a)/(F_\ell'(a)-P'(a))=S^{-1}\). Consequently,
\begin{equation}\label{eq:similarity-margin}
 \frac{D_a-1}{D_a}\le|\mu_a|\le\frac{D_a-1}{D_a-2}.
\end{equation}
The same bound with \(D=2rt\) holds uniformly. Thus the geometric argument controls the magnitude of the linear similarity factor as well as its existence. We do not claim the quantitative constants for the complementary arithmetic regimes, nor a global correspondence between the parameter locus and a Julia set.

\section{Formal verification and reproducibility}\label{sec:formal}

The accompanying 2,810-line source file, \texttt{AllSiqueira.lean}, is the source included in the accompanying archive. It proves the local-germ form of Theorem~\ref{cor:all}. The main declarations are
\begin{quote}
\texttt{SiqueiraAll.all\_pq\_transverse},\\
\texttt{SiqueiraAll.closing\_deriv\_ne\_zero}.
\end{quote}
They quantify over all natural numbers $p>q\ge1$, all complex parameters, and local differentiable germs satisfying the branch equations, eventual periodicity, minimal preperiod, strict preperiodicity and uniqueness of a bounded critical-value itinerary. The theorem's inputs are therefore supplied by Section~\ref{sec:statement}; the holomorphic implicit-function construction itself is a hand argument, not a Lean declaration.

\begin{table}[!htbp]
\centering
\small
\begin{tabular}{@{}>{\raggedright\arraybackslash}p{.35\linewidth}>{\raggedright\arraybackslash}p{.56\linewidth}@{}}
\toprule
Mathematical step & Lean declaration (namespace omitted)\\
\midrule
Finite-module integrality & \texttt{finite\_\allowbreak orbit\_\allowbreak integral}\\
Antipodal obstruction & \texttt{complex\_\allowbreak closing\_\allowbreak derivative\_\allowbreak forces\_\allowbreak exception}\\
Nonquadratic case & \texttt{nonquadratic\_\allowbreak transversality}\\
Power-of-two case & \texttt{complex\_\allowbreak quadratic\_\allowbreak two\_\allowbreak power\_\allowbreak transverse}\\
Tame quadratic case & \texttt{complex\_\allowbreak tame\_\allowbreak quadratic\_\allowbreak transverse}\\
Two images in annulus & \texttt{two\_\allowbreak actual\_\allowbreak annulus\_\allowbreak images}\\
Orbit expansion & \texttt{normalized\_\allowbreak orbit\_\allowbreak expands}\\
Wild-case closure & \texttt{wild\_\allowbreak closing\_\allowbreak derivative}\\
All exponents & \texttt{closing\_\allowbreak deriv\_\allowbreak ne\_\allowbreak zero}\\
\bottomrule
\end{tabular}
\caption{Correspondence between the qualitative proof and the archived formal development.}
\end{table}

The archived verification log records an exit status of zero with Lean~4.36.0 and Mathlib revision \href{https://github.com/leanprover-community/mathlib4/commit/fc4f59e577feb1a4956671bc04ac18aaaf8cd842}{\texttt{fc4f59e577f}}. Its axiom audit lists only \texttt{propext}, \texttt{Classical.choice} and \texttt{Quot.sound} for the two main declarations. The source has no \texttt{sorry} or additional axiom declarations. The archive includes the toolchain, Lake configuration and checksums. From a pinned Mathlib checkout with its cache installed, the replay command is
\begin{verbatim}
lake env lean -DwarningAsError=true AllSiqueira.lean
\end{verbatim}
A fresh strict replay on January 1, 2027, using the same pinned toolchain and cached dependencies, completed with exit status zero; all 63 axiom reports reproduce the archived output exactly. The Lean source is unchanged. The stronger parameter-dependent annulus, the derivative-series estimates and the similarity-factor bounds in Sections~\ref{sec:annulus}--\ref{sec:consequence} are hand proofs and are not covered by the formal verification. Nor does the formal proof establish the external similarity theorem itself.

\section*{Acknowledgment and disclosure}
The author acknowledges Siqueira's formulation of the problem and the complementary results of Morales and Siqueira. OpenAI language models assisted with proof exploration, formalization, audit and manuscript preparation. The author is responsible for the mathematical statements and their presentation.

\end{document}